\documentclass[11pt]{article}
\usepackage{latexsym,amsthm,verbatim,ifthen,graphicx,color,mathrsfs}
\usepackage[all]{xy}
\usepackage{color}
\usepackage[symbol]{footmisc}

\usepackage{color}

\usepackage{lscape}
 \usepackage[ansinew]{inputenc}
 \usepackage{multicol}
 \usepackage[all]{xy}\xyoption{poly}
 \usepackage{mathrsfs}
\usepackage[psamsfonts]{eucal}
\usepackage{amssymb, amsmath}
\usepackage{geometry}
\usepackage{enumerate}
\usepackage{float}

\newtheorem{theorem}{Theorem}[section]
\newtheorem*{theorem*}{Theorem}
\newtheorem{corollary}[theorem]{Corollary}
 
 \newtheorem{proposition}[theorem]{Proposition}
 \theoremstyle{definition}
 \newtheorem{definition}[theorem]{Definition}

 \newtheorem{rem}[theorem]{Remark}

\def\bq{\mathbb{Q}}

    \newcommand{\lasu}{{\mathfrak{L}}}

 \newcommand{\lib }{\mathbb{L}}
  \newcommand{\coprodc}{\,\widehat{\amalg }\,\,}
\newcommand{\catcdga}{\operatorname{{\bf cdga}}}
\newcommand{\cat}{\operatorname{{\rm cat}}}
\newcommand{\catdgl}{\operatorname{{\bf dgl}}}
\newcommand{\catcdgl}{\operatorname{{\bf cdgl}}}
\newcommand{\catss}{\operatorname{{\bf sset}}}
\newcommand{\catdglc}{\operatorname{{\bf dglc}}}
\newcommand{\cale}{{\mathcal E}}
\newcommand{\calcd}{{\mathcal C}^{\scriptscriptstyle\vee}}

    \newcommand{\id}{\operatorname{{\rm id}}}
 \newcommand{\calc}{{\mathcal C}}

   \newcommand{\libc}{{\widehat\lib}}
      \newcommand{\libb}{{\overline\lib}}

\usepackage{hyperref}
\usepackage{physics}
\hypersetup{
    colorlinks=true,
    linkcolor=blue,
    filecolor=magenta,
    urlcolor=cyan,
    citecolor=blue,
}

\theoremstyle{remark}

\usepackage{stmaryrd}
\usepackage{ textcomp }

\begin{document}

\title{LS category of commutative algebras and complete Lie algebras}

\author{Yves F\'elix and Aniceto Murillo}

\maketitle

\begin{abstract} 
We prove that, for every connected complex $X$ of finite type,
the LS category of its minimal Sullivan model equals the least $n$
for which its minimal complete Lie model is a homotopy retract of a suitable notion of
an $n$-cone. The proof relies on an algebraic characterization
of LS category for cohomologically connected cdga's in terms of
elementary $n$-fibres.
\end{abstract}

\section*{Introduction}

The Lusternik--Schnirelmann category of a space $X$, denoted by
$\cat X$, is the least integer $n\geq 0$ such that $X$ admits an
open cover by $n+1$ sets whose inclusions in $X$ are null-homotopic.
Despite its simple definition, this invariant is often difficult
to compute. However, for a simply connected rational space of finite type,
its LS category can be read from either of its classical
algebraic models \cite{fehatho}.

In the Sullivan model  one asks how far word length
can be truncated while retaining the original algebra as a homotopy
retract. In the Quillen model, one asks how many stages of cone
attachments are needed to obtain a differential graded Lie algebra
of which the original model is a homotopy retract. The agreement between these descriptions
rests on the classical equivalences between the homotopy categories of these algebraic models and the rational homotopy category of simply connected complexes. 

Both questions still make sense for a connected complex $X$. Its minimal Sullivan model $m_X$ defines the invariant
$\cat_0 X=\cat m_X$ \cite{fehatho2}. On the other hand, $X$ also admits a minimal
 Lie model $L_X$ in the category of complete differential graded Lie algebras \cite{bufemutan0}.
In this setting, however, it is less clear how to translate the
geometric construction of cones into Lie algebra terms. We use
complete differential graded Lie algebras of profinite type to
define cone attachments and, for such an algebra $L$, define its
LS category $\cat L$ as the least $n$ such that $L$ is a homotopy
retract of an $n$-cone, see \S\ref{conocat}. Our main result is Theorem \ref{main}:
\begin{theorem*} Let $X$ be a connected complex of finite type. Then,
$$
\cat m_X=\cat L_X.
$$
\end{theorem*}
To prove this equality, we also need a description of LS category
in terms of elementary fibres on the commutative side. In this
generality, such a description cannot be deduced from the classical
correspondence between homotopy cofibres of spaces and homotopy
fibres of their models. We therefore give a direct algebraic proof and show, see Corollary \ref{catfibra}:

\begin{theorem*} Let $F$ be the homotopy fibre of a morphism $A\to C$ of cohomologically connected cdga's. Then, $\cat F\le \cat A+1$.
\end{theorem*}

This bound is one ingredient in Theorem~\ref{nfibra}, where we
prove that $\cat A\leq n$ if and only if $A$ is a homotopy retract
of an elementary $n$-fibre.

Finally we are able to compare elementary $n$-fibers on the commutative side with $n$-cones on the Lie side by means of the functors $\cale$ and the continuous cochains $\calcd$. Both are introduced in \S\ref{final}, where we prove our main result.

\medskip

Throughout, we work over $\bq$ and use standard notation.

\section{LS category of commutative algebras}
\subsection{Preliminaries}
 For what follows we refer to \cite{fehatho2} or,  in the simply connected context, to \cite{fehatho} 
We denote by $\catcdga$ the category of nonnegatively graded commutative
differential graded algebras (henceforth cdga's)  equipped with the model structure
in which the weak equivalences are the quasi-isomorphisms and the
fibrations are the degreewise surjections. Thus, two cdga's have the same homotopy type if and only if they are
connected by a zigzag of quasi-isomorphisms, and we say that
they are \emph{quasi-isomorphic}.

We write $(A,d)$ for a cdga, or simply $A$ when the differential is understood.
Degrees are written as superscripts, and the differential raises degree by one.
A cdga $A$ is \emph{connected} if $A^0=\bq$ and \emph{cohomologically connected}
(\emph{c-connected}) if $H^0(A)=\bq$.

A {\em Sullivan algebra} is a cdga $(\land V,d)$ where $\land V$ denotes the free commutative algebra generated by a vector space $V=V^{\ge 1}$ which can be written as the union of an increasing family of subspaces $V(0)\subset V(1)\subset\dots \subset V(n)\subset\dots$ for which $dV(0)=0$ and $dV(n)\subset \land V(n-1)$ for $n\ge 1$. A Sullivan algebra is {\em minimal} if $dV\subset \land^{\ge2}V$.

 Every c-connected cdga $A$ admits a \emph{Sullivan model}, that is, a
quasi-isomorphism\break $(\land V,d)\xrightarrow{\simeq}A$ from a Sullivan
algebra. The model can be chosen minimal, in which case $(\land V,d)$
is unique up to isomorphism.
 
 The functors of piecewise linear forms and Sullivan realization form a Quillen adjunction 
 $$
 \xymatrix{\catss& \catcdga \ar@<0.75ex>[l]^(.47){\langle\,\cdot\,\rangle}
\ar@<0.75ex>[l];[]^(.50){A_{PL}}\\}
$$ and the {\em Sullivan minimal model} of a connected space $X$ is the minimal Sullivan model $m_X=(\land V,d)$ of $A_{PL}(X)$.  The quasi-isomorphism $m_X \xrightarrow{\simeq} A_{PL}(X)$ is adjoint to the
\emph{realization map}
$$
X \longrightarrow X_\bq := \langle m_X\rangle.
$$
There are isomorphisms $H(m_X)\cong H^*(X;\bq)$ and
$(V^n)^\sharp\cong\pi_n(X_\bq)$ for $n\geq 1$, where in degree one the dual of 
$V^1$ carries a group structure closely related to the BCH law
\cite[\S8.2]{feha}.

If $X$ is of finite type, the rationalization map agrees up to homotopy with the
Bousfield--Kan $\bq$-completion and therefore, if $X$ is also nilpotent, it is the
classical rationalization. 

\subsection{LS category and elmentary $\mathbf{n}$-fibres}
We recall  the general notion of Lusternik--Schnirelmann category for c-connected cdga's, see \cite[\S9]{fehatho2}.

\begin{definition}\label{lscat} The \emph{LS category} of a c-connected cdga $A$, denoted by $\cat A$,
is the least $n\geq 0$ such that $A$ is a homotopy retract of a connected
cdga $B$ with $(B^+)^{n+1}=0$. 
Equivalently, if $(\land V,d)$ is the Sullivan minimal model of $A$,
then $\cat A$ is the least $n$ for which the canonical projection
$
(\land V,d)\to (\land V/\land^{>n}V,\bar d)
$
admits a homotopy retraction.

Given a connected space $X$ we set $\cat_0 X=\cat A_{PL}(X)$. It turns out that $\cat_0 X$ is a lower bound for both $\cat X$ and $\cat X_\bq$. Furthermore, if $X$ is a simply connected complex of finite type, then $\cat_0 X=\cat X_\bq$.
\end{definition}
The following result is central to this section.  

\begin{theorem}\label{homofibra}
Let $A$ be a cdga  quasi-isomorphic to a connected cdga $B$ with
$(B^+)^{n}=0$. Then, the homotopy fibre of any  morphism  $A\to C$, with $C$ c-connected,  is quasi-isomorphic to a connected cdga $E$ with
$(E^+)^{n+1}=0$.
\end{theorem}
\begin{proof} Recall that the homotopy fibre of a cdga morphism $f\colon A\to C$ is
the homotopy pullback of $A\xrightarrow{f}C\leftarrow\bq$, where the
second map is the unit of $C$.

Let $M$ be a Sullivan model of 
$A$ (and hence of $B$), and factor the
composite $M\to A\xrightarrow{f}C$ as a relative Sullivan extension
followed by a quasi-isomorphism,
$$
M \hookrightarrow M\otimes\land Z \xrightarrow{\simeq} C.
$$
Pushing out along $M\xrightarrow{\simeq}B$ gives an inclusion
$i\colon B\hookrightarrow R=B\otimes\land Z$. Since pushout along a
relative Sullivan extension preserves quasi-isomorphisms, $i$ and $f$
have quasi-isomorphic homotopy fibres.

On the other hand, and as usual, we factor  the inclusion  $\bq\to R$   as a quasi-isomorphism followed by a surjection: Let $\land(t,dt)$ be the Sullivan algebra in which $t$ has degree 0, and consider the augmentations 
$\mathrm{ev}_0,\mathrm{ev}_1\colon \land(t,dt)\to\bq$, given by $\mathrm{ev}_i(t)=i$, $i=0,1$. Set
$$
\begin{aligned}
&\Omega_0=\ker \mathrm{ev}_0=\land^+t\oplus (\land t) dt,\\
&\Omega_{01}=\ker \mathrm{ev}_0\cap\ker \mathrm{ev}_1=(\land^+t) (t-1)\oplus (\land t) dt,
\end{aligned}
$$
and write 
$$
R=\bq\oplus \bar R\quad\text{with}\quad \bar R=(B^+\otimes\land Z)\oplus 
 \land^+Z.
$$
As usual, the {\em pointed path space} of $R$ is defined as
$$
{\cal P}R=\bq\oplus (\bar R\otimes\Omega_0).
$$
Since $\Omega_0$ is acyclic, and the morphism ${\cal P}R\to R$ induced by $\mathrm{ev}_1$ on $\Omega_0$ is surjective, the factorization
$$
\bq\stackrel{\simeq}{\longrightarrow}\mathcal P R
   \longrightarrow R
$$
 shows that $P=B\times_R{\cal P}R$ models the homotopy fibre of $i$, and hence that of $f$. 
 
Let $J=B^+\otimes\land Z$. Since $J$ is a differential ideal and
$J^n=0$, the subspace
$$
S=\bq\oplus\bigl(J\otimes\Omega_0+\bar R\otimes\bq\,dt\bigr)
$$
is a connected sub-cdga of $\mathcal P R$ and $(S^+)^{n+1}=0$. Therefore, the subcdga $E=B\times_R S$ of $P$ is also connected and $(E^+)^{n+1}=0$.
It remains to show that the inclusion $E\hookrightarrow P$ is a quasi-isomorphism. Indeed,
$$
P/E\cong \land^+Z\otimes (\Omega_{01}/\bq dt)
$$
But now, take into account that
$
H^*(\Omega_{01})=H^1(\Omega_{01})=\bq[dt]$
so that $\Omega_{01}/\bq dt$ is acyclic and the assertion follows. 
\end{proof}

\begin{corollary}\label{catfibra} Let $F$ be the homotopy fibre of a morphism $A\to C$ of c-connected cdga's. Then, $\cat F\le \cat A+1$.\hfill$\square$.
\end{corollary}

\begin{rem}\label{porquealgebra}
In the simply connected case of finite rational type, homotopy cofibres
of maps of spaces correspond under Sullivan models to homotopy fibres
of cdga morphisms, and conversely. Thus, Corollary~\ref{catfibra} follows
from the classical inequality $\cat C_g\leq\cat X+1$ for the homotopy
cofibre of $g\colon Y\to X$. However, in the general context, a c-connected cdga need not
be a model of a space, so this argument does not apply. Furthermore, whether every
c-connected cdga whose cohomology is of finite type is a model of a
CW complex remains open.

The same realization problem prevents a direct topological proof of the
characterization of LS category in terms of elementary fibres given below.
\end{rem}

\begin{definition}
A cdga is an \emph{elementary $1$-fibre} if it is quasi-isomorphic
to $(\bq\oplus U,0)$ for some positively graded vector space $U$
with $U^2=0$.

For $n\geq 2$, a cdga is an \emph{elementary $n$-fibre} if it is
quasi-isomorphic to the homotopy fibre of a morphism
$$
f\colon B\longrightarrow (\bq\oplus U,0),
$$
where $B$ is an elementary $(n-1)$-fibre and $U$ is as above.
\end{definition}

Observe that the homotopy fibre of $f$  can be computed by factoring $f$ as the composition
$$
B \stackrel{\simeq}{\longrightarrow} B\oplus(U\oplus dU)
  \stackrel{g}{\longrightarrow} (\bq\oplus U,0),
$$
where $(U\oplus dU)^2=0$. The map $g$
extends $f$ by $g(u)=u$ and $g(du)=0$. Since $g$ is surjective,
 the homotopy fibre of $f$ is then modeled by $\bq\oplus \ker g$.
 
 \begin{theorem}\label{nfibra}
Let $A$ be a c-connected cdga. Then $\cat A\leq n$
if and only if $A$ is a homotopy retract of an elementary $n$-fibre.
\end{theorem}
\begin{proof}
By Corollary~\ref{catfibra} and induction, every elementary
$n$-fibre has LS category at most $n$, and so does any of its
homotopy retracts.

Conversely, suppose that $\cat A\leq n$ and let $(\land V,d)$ be
the Sullivan minimal model of $A$. Write
$$
B_k=(\land V/\land^{>k}V,\bar d).
$$
Since $A$ is a homotopy retract of $B_n$, it suffices to show
by induction that $B_k$ is an elementary $k$-fibre. For $k=1$, 
 $B_1=(\bq\oplus V,0)$, with $V^2=0$.

For $k\geq 2$, set $U=s^{-1}\land^k V$ and form the cdga
$$
B_k\oplus U,\qquad
D|_{B_k}=\bar d,\qquad D(s^{-1}a)=a,\qquad B_k^+U=U^2=0.
$$
Note that the projection   $B_k\oplus U\xrightarrow{\simeq} B_{k-1}$
is a quasi-isomorphism since its kernel
$\land^k V\oplus s^{-1}\land^k V$ is contractible. Thus, by induction  $B_k\oplus U$
is an elementary $(k-1)$-fibre.

Finally, the projection $B_k\oplus U\to(\bq\oplus U,0)$ is a surjective map whose homotopy fiber is then $B_k$.  
\end{proof}

\section{LS category of complete Lie algebras}
\subsection{Preliminaries}

For a detailed account, we refer to \cite{bufemutan0}.
We write $L$, or $(L,d)$ if we  want to specify the differential,  for a differential graded Lie algebra
(dgl). Degrees are written as subscripts, and the differential lowers
degree by one. A dgl is \emph{connected} if it is concentrated in
nonnegative degrees. A \emph{filtration} of a dgl $L$ is a decreasing sequence of differential
Lie ideals
$$
L=F^1\supseteq F^2\supseteq\cdots
$$
such that $[F^p,F^q]\subseteq F^{p+q}$ for all $p,q\geq 1$.
One example is the \emph{lower central series}, defined by
$L^1=L$ and $L^{n+1}=[L,L^n]$ for $n\geq 1$.

A \emph{complete differential graded Lie algebra} (cdgl) is a dgl $L$
equipped with a filtration $\{F^n\}_{n\geq 1}$ for which the natural map
$$
L\longrightarrow\varprojlim_n L/F^n
$$
is an isomorphism. We denote by $\catcdgl$ the category of cdgl's
and filtration-preserving dgl maps.
The \emph{completion} of a filtered dgl $L$ is
$$
\widehat L=\varprojlim_n L/F^n
$$
which  is complete with respect to the filtration
$\{\ker(\widehat L\to L/F^n)\}_{n\ge 1}$.
In particular, the \emph{free complete graded Lie algebra} on a graded
vector space $V$ is the completion of the free graded Lie algebra $\lib(V)$
with respect to its lower central series. We denote it by
$$
\libc(V)=\varprojlim_n\lib(V)/\lib(V)^n.
$$
By abuse of terminology, we call any cdgl of the form $(\libc(V),d)$
a \emph{free cdgl}. A \emph{Lie model} of a connected cdgl $L$ is a
connected free cdgl $(\libc(V),d)$ equipped with a quasi-isomorphism
$(\libc(V),d)\xrightarrow{\simeq}L$. The model is \emph{minimal} if
the linear part of $d$ vanishes. Every connected cdgl admits a minimal
Lie model, unique up to cdgl isomorphism.

The homotopy theory of cdgl's is based on the existence of  a pair of adjoint functors, {\em (global) model} and {\em realization}, see \cite[\S6]{bufemutan0},
$$
\xymatrix{ \catss& \catcdgl \ar@<0.75ex>[l]^(.50){\langle\,\cdot\,\rangle}
\ar@<0.75ex>[l];[]^(.50){\lasu}\\},
$$
which extend, up to homotopy, Quillen's classical functors in the  simply connected setting, see  \cite{fefuenmu0}.

The category $\catcdgl$ inherits by transfer from $\catss$ a cofibrantly generated model structure  \cite[\S8]{bufemutan0}, for which these functors become a Quillen pair. Quasi-isomorphisms  are weak equivalences and fibrations are surjections only for cdgl morphisms between connected cdgl's. 

Let $X$ be a reduced simplicial set. Its unique vertex $a$ determines
a Maurer--Cartan element of $\lasu_X$, also denoted by $a$. Set
$\lasu_X^a=\lasu_X/(a)$, where $(a)$ is the differential ideal generated
by $a$. A \emph{Lie model of $X$} is a Lie model of $\lasu_X^a$, and
the \emph{minimal model of $X$} is the minimal Lie model $(\libc(V),d)$
of $\lasu_X^a$, see \cite[\S8.4]{bufemutan0}.

If $(\libc(V),d)$ is the minimal Lie model of $X$, then $sV\cong \widetilde H_*(X;\bq)$. Furthermore, see \cite{fefuenmu1}, the realization $\langle(\libc(V),d)\rangle$ is homotopy equivalent to the Bousfield--Kan $\bq$-completion of $X$. 

\subsection{LS category and $\mathbf{n}$-cones}\label{conocat}

A particular class of cdgl's will be important in what follows

\begin{definition}\label{profinite} 
A cdgl $L=\varprojlim_n L/F^n$ is of {\em profinite type} if each quotient $L/F^n$ is of finite type.

For instance, the {\em pronilpotent completion} of a finitely generated dgl $L$, that is, the completion of $L$ with respect to the lower central series filtration, $\hat L=\varprojlim_n L/L^n$, is of profinite type. In particular, any free cdgl $(\libc(V),d)$ in which $V$ is of finite type is of profinite type. 
\end{definition}

We provide another example, essential in what follows.
Here we work with complete graded Lie algebras (cgl's),
with no differential specified. 

\begin{definition}\label{libb}
Let $V$ be the inverse limit of a tower of nonnegatively graded vector spaces with surjective bonding maps
$$
\cdots\longrightarrow V_{[n]}\longrightarrow V_{[n-1]}
\longrightarrow\cdots\longrightarrow V_{[1]}.
$$
For this tower, define
$$
\libb(V)=\varprojlim_n \lib(V_{[n]})/\lib(V_{[n]})^n.
$$
If $V$ is of finite type, we may take the constant tower on $V$,
in which case $\libb(V)=\libc(V)$.
\end{definition}

\begin{proposition}\label{libb2}
$\libb(V)$ is a cgl. If each $V_{[n]}$ is of finite type, then
$\libb(V)$ is of profinite type.
\end{proposition}

\begin{proof}
For each $n\ge 1$, let $F^n$ be the kernel of the projection
$
\libb(V)\longrightarrow
\lib(V_{[n]})/\lib(V_{[n]})^n$.
Since these projections are surjective, we have
$$
\libb(V)/F^n\cong \lib(V_{[n]})/\lib(V_{[n]})^n,
\qquad
\libb(V)\cong\varprojlim_n \libb(V)/F^n.
$$
However, the descending sequence of ideals $\{F^n\}_{n\ge 1}$
need not satisfy $[F^p,F^q]\subset F^{p+q}$ and hence may fail to be a filtration.
For example, take $V_{[1]}=V_{[2]}=\mathbb Qx$ and
$V_{[n]}=\mathbb Qx\oplus\mathbb Qy$ for $n\ge 3$, with $x$ and $y$
in degree zero and the evident projections. Then $x\in F^1$ and
$y\in F^2$, but $[x,y]$ survives in
$\lib(V_{[3]})/\lib(V_{[3]})^3$, so $[x,y]\notin F^3$. 

 To obtain a filtration compatible with the Lie bracket we  write
$V_{[n]}=W_{[1]}\oplus\cdots\oplus W_{[n]}$, where $W_{[1]}=V_{[1]}$ and
$W_{[n]}=\ker(V_{[n]}\to V_{[n-1]})$ for $n\ge 2$. Assign weight $i$
to the generators in $W_{[i]}$ and give each Lie monomial the sum of the
weights of its letters.

Write $A_n=\lib(V_{[n]})/\lib^{\ge n}(V_{[n]})$ and let
$(A_n)_{\ge p}$ denote its ideal of elements of weight at least $p$.
Define
$$
G^p=\ker\bigl(\libb(V)\longrightarrow A_p
                    \longrightarrow A_p/(A_p)_{\ge p}\bigr).
$$
 Thus a compatible family
$(a_n)_n\in\libb(V)$ belongs to $G^p$ precisely when each $a_n$ has weight
at least $p$. It follows  that  $\{G^n\}_{n\ge 1}$ forms
a descending sequence, $G^1=\libb(V)$ and $[G^p,G^q]\subseteq G^{p+q}$ for every $p,q\ge 1$.

Finally, every monomial in $A_n$ has length at most $n-1$ and each
of its letters has weight at most $n$. Hence
$$
G^{n(n-1)+1}\subseteq F^n\subseteq G^n.
$$
This implies that 
\begin{equation}\label{formula2}
\libb(V)\cong\varprojlim_n \libb(V)/F^n\cong \varprojlim_n\libb(V)/G^n
\end{equation}
which proves that $\libb(V)$ is a cgl. If each $V_{[n]}$ is of
finite type, then so is $A_n$, since it involves only bracket
lengths less than $n$. Consequently,
$\libb(V)/G^n\cong A_n/(A_n)_{\ge n}$ is of finite type as well.
\end{proof}

We conclude with the following definition, in which all cdgl's are
assumed to be of profinite type. Moreover, whenever we write $\libb(V)$,
we take $V$ to be the inverse limit of a specified tower of graded
vector spaces of finite type, as in the preceding proposition.

\begin{definition}\label{nconocat}
(1) Given a cdgl morphism $\varphi\colon(\libb(V),0)\to L$, its
\emph{cone} is the cdgl $(L\coprodc\libb(sV),d)$, where $d$ extends
the differential of $L$ and $d(sv)=\varphi(v)$ for $v\in V$.

\medskip

(2) A cdgl is a \emph{$1$-cone} if it is quasi-isomorphic to
$(\libb(V),0)$ for some $V$. For $n\geq 2$, a cdgl is an
\emph{$n$-cone} if it is quasi-isomorphic to the cone of a morphism
$(\libb(V),0)\to M$, where $M$ is an $(n-1)$-cone.

\medskip

(3) The \emph{LS category} of a cdgl $L$ of profinite type,
denoted by $\cat L$, is the least $n$ such that $L$ is a homotopy
retract of an $n$-cone.
\end{definition}

\begin{rem}\label{conoclasico}
In the simply connected case, the generating spaces are concentrated
in positive degrees. For such a space $V$, the constant tower on $V$
gives, without any finiteness assumption,
$$
\libb(V)=\libc(V)=\lib(V).
$$
Thus, the construction above  recovers the classical
notion of an $n$-cone, namely a dgl quasi-isomorphic to a free dgl
of the form
$$
\bigl(\lib(V_{[0]}\oplus\cdots\oplus V_{[n-1]}),d\bigr),
$$
where $dV_{[0]}=0$ and
$$
dV_{[i]}\subseteq\lib(V_{[0]}\oplus\cdots\oplus V_{[i-1]}),
\qquad 1\leq i<n.
$$
Therefore, for simply connected dgl's and taking constant towers throughout, Definition \ref{nconocat}(3)
recovers the classical definition of LS category in terms of
homotopy retracts of $n$-cones, without any finiteness assumption
on the generating spaces.
\end{rem}

\section{Sullivan and Lie models yield the same LS category}\label{final}

Here we prove our main result:
\begin{theorem}\label{main}
Let $X$ be a connected complex of finte type and denote by $m_X$ and $L_X$ its minimal Sullivan and Lie model respectively. Then,
$$
\cat m_X=\cat L_X.
$$
\end{theorem}
In particular, as recalled in Definition \ref{lscat} both invariants coincide with $\cat_0 X$, a lower bound for both  $\cat X$ and $\cat X_\bq$ (see Definition~\ref{lscat}). 

The rest of the section is devoted to the proof of this result. 
We first introduce the tools which let us connect these two invariants. 

On the one hand, see \cite{mi} for an extended discussion, or \cite[\S1.2]{bufemutan0} for a short overview, recall that a {\em graded Lie coalgebra} is a graded vector space with a comultiplication $\Delta\colon V\to V\otimes V$ such that its dual
$$
V^\sharp\otimes V^\sharp\longrightarrow (V\otimes V)^\sharp\stackrel{\Delta^\sharp}{\longrightarrow} V^\sharp$$
defines a Lie algebra structure on $V^\sharp$. Equivalently,
$$
(\mathrm{id}+\tau)\circ\Delta=0\quad\text{and}\quad (\mathrm{id}+\sigma+\sigma^2)\circ(\mathrm{id}\otimes \Delta)\circ\Delta=0
$$
where $\tau$ is the graded permutation and $\sigma$ is the graded cyclic permutation. 

As a particular case consider the tensor coalgebra $(T^c(V),\Delta)$ on the graded vector space $V$ which becomes a Lie coalgebra with the comultiplication $\Delta-\tau\Delta$. This structure  also induces a Lie coalgebra structure on the indecomposables for the shuffle product. This is $\lib^c(V)$,  the {\em free Lie coalgebra} generated by $V$,
$$
\lib^c(V)=T^c(V)/\,T^c(V)\cdot T^c(V).
$$
A {\em differential graded Lie coalgebra}, dglc for short, is a graded Lie coalgebra with a differential $d$ compatible with the comultiplication $\Delta$,
$$
\Delta\circ d= (d\otimes \mathrm{id}+\id\otimes d)\circ\Delta.
$$
We denote by $\catdglc$ the category of dglc's. We shall use the following identification, valid only whenever $V$ is of
finite type \cite[Prop.~3.23]{bufemutan0},
\begin{equation}\label{formula}
{\lib^c(V)}^\sharp\cong\libc(V^\sharp).
\end{equation}
\begin{definition}\label{funtore}
\textup{\cite[\S2.2]{bufemutan0}, \cite[\S4]{siwal}} Denote by $\catcdga^\varepsilon$ the category of augmented cdga's. For such a cdga $A$, let $\overline{A}$ be its augmentation ideal and denote by $B(s\overline{A})$ the usual bar construction. Since the differential preserves the ideal generated by the shuffle products, it induces a differential $d$ on the indecomposables. We define the functor
$$
\cale\colon\catcdga^\varepsilon\longrightarrow\catdglc,\quad \cale(A)=(\lib^c(s\overline{A}),d).
$$
\end{definition}

On the other hand, recall the classical Chevalley--Eilenberg cochain functor
$$
\calc^*\colon\catdgl^{\mathrm{ft}}_0\longrightarrow \catcdga,\quad \calc^*(L)=(\land(sL)^\sharp,d),
$$
from the category of connected, finite-type dgl's, where the differential decomposes into a linear and a quadratic part, $d = d_1 + d_2$, defined on generators by
$$
\begin{aligned}
\langle d_1 v, sx \rangle &= (-1)^{|v|} \langle v, sdx \rangle, \\
\langle d_2 v, sx \wedge sy \rangle &= (-1)^{|y|+1} \langle v, s[x,y] \rangle.
\end{aligned}
$$
 This functor can be extended to cdgl's as follows,
\begin{definition}
The \emph{continuous cochain functor} 
$$
\calcd\colon \catcdgl_0^{\mathrm{p\text{-}ft}}
\longrightarrow\catcdga
$$
is the contravariant functor from the category of connected cdgl's of profinite type that assigns to each $L=\varprojlim_n L/F^n$ the cdga
$$
\calcd(L)=\varinjlim_n \calc^*(L/F^n).
$$
\end{definition}

\begin{proof}[Proof of Theorem~\ref{main}]
Let $m_X=(\land V,d)$ be the minimal Sullivan model of a connected
complex $X$ of finite type, and assume that $\cat(m_X)\leq n$.
By Theorem~\ref{nfibra} and its proof, $m_X$ is a homotopy retract
of the elementary $n$-fibre
$
B_n=(\land V/\land^{>n}V,\bar d)
$.
Hence, since $\cale$ preserves quasi-isomorphisms
\cite[Prop.~2.10]{bufemutan0},
$\cale(m_X)^\sharp$ is a homotopy retract of $\cale(B_n)^\sharp$.
However, by \cite[Thm.~10.1]{bufemutan0}, $\cale(m_X)^\sharp$ is
quasi-isomorphic to $L_X$ so it suffices to show that
$\cale(B_n)^\sharp$ is an $n$-cone. We proceed by induction on $n$.

Since $H^*(X;\bq)$ is of finite type, the construction of the minimal
Sullivan model gives $V$ of at most countable dimension. Write $V=\bigcup_{r\geq 1}V_r$ as an increasing union of
finite-dimensional graded subspaces with $dV_r\subseteq\land V_r$ so that $A_r=(\land V_r,d)$ is a connected sub-cdga
of finite type for which $m_X=\cup_{r\geq 1}A_r$. Furthermore, for each $n\ge 1$,
the images $A_{r,n}$ of the $A_r$'s under the projection $m_X\to B_n$ express
$B_n=\cup_{r\ge 1}A_{r,n}$ also as an increasing union of connected sub-cdga's of finite type.

For $n=1$, we have $B_1=(\bq\oplus V,0)$ with trivial multiplication
on $V$. Thus $\cale(B_1)^\sharp$ has zero differential. Since
$V=\bigcup_{r\geq 1}A_{r,1}^+$ and $\lib^c$ preserves filtered
colimits, we have
$$
\cale(B_1)^\sharp
=\bigl(\lib^c(sV)\bigr)^\sharp
\cong \bigl(\varinjlim_r\lib^c(sA_{r,1}^+)\bigr)^\sharp
\cong \varprojlim_r\bigl(\lib^c(sA_{r,1}^+)\bigr)^\sharp.
$$
Set $W_{[r]}=(sA_{r,1}^+)^\sharp$ so that these spaces form a tower of
finite type graded vector spaces whose inverse limit $W=\varprojlim_r W_{[r]}$ is naturally
identified with $(sV)^\sharp$.
By~\eqref{formula} 
$$
\begin{aligned}
\cale(B_1)^\sharp
&\cong \varprojlim_r \libc(W_{[r]})\\
&\cong \varprojlim_{r,p}
  \lib(W_{[r]})/\lib(W_{[r]})^p\\
&\cong \varprojlim_m
  \lib(W_{[m]})/\lib(W_{[m]})^m
= \libb(W).
\end{aligned}
$$
Hence $\cale(B_1)^\sharp\cong (\libb(W),0)$ is a $1$-cone.

For $n\geq 2$ assume that
$L_{n-1}=\cale(B_{n-1})^\sharp$ is an $(n-1)$-cone. Note that the splitting
$B_n^+=B_{n-1}^+\oplus\land^n V$ restricts at each stage $A_{r,n}^+=A_{r,n-1}^+\oplus\land^n V_r$. Hence,  by the same inverse limit description as
above, the underlying cgl of $\cale(B_n)^\sharp$ is
$$
L_{n-1}\coprodc\libb(U_n),
\qquad
U_n=(s\land^n V)^\sharp
=\varprojlim_r(s\land^n V_r)^\sharp.
$$
The projection $B_n\to B_{n-1}$ induces the inclusion
$L_{n-1}\hookrightarrow \cale(B_n)^\sharp$. Moreover, it follows directly from the definition of 
 the  differential that $dU_n\subseteq L_{n-1}$ so that $\cale(B_n)^\sharp$ is the cone of
$$
(\libb(s^{-1}U_n),0)\longrightarrow L_{n-1},
\qquad s^{-1}u\longmapsto d u.
$$
Thus $\cale(B_n)^\sharp$ is an $n$-cone, completing the induction.

Conversely, suppose that $\cat L_X\leq n$. Since $X$ is of finite
type, its minimal Lie model $L_X$ is a free cdgl on a graded vector
space of finite type. Thus $L_X$ is of profinite type with respect
to its bracket length filtration.

Let $L$ be an $n$-cone of which $L_X$ is a homotopy retract.
Since $\calcd$ preserves quasi-isomorphisms \cite[Thm.~11.1]{feha},
$\calcd(L_X)$ is a homotopy retract of $\calcd(L)$.
 As $\calcd(L_X)\simeq m_X$
\cite[Thm.~10.8]{bufemutan0}, it suffices by Theorem~\ref{nfibra}
to show that $\calcd(L)$ is an elementary $n$-fibre.

For $n=1$, consider a $1$-cone  $L=(\libb(W),0)$ in which $W$ is the inverse limit of the tower $\{W_{[m]}\}_{m\ge 1}$ of finite type vector spaces. Then, by equation (\ref{formula2}) in the proof of Proposition \ref{libb2},
$$
\calcd(L)
=\varinjlim_m\calc^*(L/G^m)
\cong\varinjlim_m\calc^*(L/F^m)
\cong\varinjlim_m
\calc^*\bigl(\lib(W_{[m]})/\lib^{\geq m}(W_{[m]})\bigr).
$$
Note that, as in the forward implication, the last colimit can be written  as
$$
\varinjlim_{r,p}
\calc^*\bigl(\lib(W_{[r]})/\lib^{\geq p}(W_{[r]})\bigr).
$$
For fixed $r$, the  projection 
gives a natural quasi-isomorphism
$$
\varinjlim_p
\calc^*\bigl(\lib(W_{[r]})/\lib^{\geq p}(W_{[r]})\bigr)
\xrightarrow{\simeq}
\bigl(\bq\oplus(sW_{[r]})^\sharp,0\bigr),
$$
with trivial multiplication on $(sW_{[r]})^\sharp$. Taking the
colimit over $r$ gives
$$
\calcd(L)\xrightarrow{\simeq}(\bq\oplus U,0)\quad\text{with}\quad 
U=\varinjlim_r(sW_{[r]})^\sharp,
$$
which exhibits $\calcd(L)$ as an elementary $1$-fibre.

For $n\geq 2$, write
$$
L=(L_{n-1}\coprodc\libb(sU),d),
$$
where $L_{n-1}$ is an $(n-1)$-cone and $d(su)=\varphi(u)$ for
some morphism $\varphi\colon(\libb(U),0)\to L_{n-1}$.
By induction, $\calcd(L_{n-1})$ is an elementary $(n-1)$-fibre.
Let $\pi$ be the quasi-isomorphism obtained in the case $n=1$, and set
$$
f=\pi\circ\calcd(\varphi)\colon\calcd(L_{n-1})\longrightarrow
(\bq\oplus V,0).
$$
It therefore suffices to show that $\calcd(L)$ models the homotopy
fibre of $f$.

By \cite[Prop.~14.6(i)]{feha}, applied to a {\em profree extension}
representing $\varphi$ in the sense of \cite[\S\S12, 13.1]{feha},
$\calcd(L)$ models the homotopy fibre of $\calcd(\varphi)$, since
the quotient of this extension models $L$. As $\pi$ is a
quasi-isomorphism, $\calcd(L)$ also models the homotopy fibre of $f$.
By induction, $\calcd(L_{n-1})$ is an elementary $(n-1)$-fibre,
so $\calcd(L)$ is an elementary $n$-fibre.
\end{proof}

\bigskip
\noindent {\sc Institut de Math\'ematiques et Physique, Universit\'e Catholique de Louvain, Chemin du Cyclotron 2,
1348 Louvain-la-Neuve,
         Belgique}.

\noindent\texttt{yves.felix@uclouvain.be}

\medskip

\noindent{\sc Departamento de \'Algebra, Geometr\'{\i}a y Topolog\'{\i}a, Facultad de Ciencias, Universidad de M\'alaga, Blvr. Louis Pasteur 31, 29010 M\'alaga, Spain.}

\noindent
\texttt{aniceto@uma.es}

\end{document}